\documentclass[11pt]{amsart}

\usepackage[utf8]{inputenc}
\usepackage{amsmath,amssymb,amsthm,mathtools}
\usepackage{enumitem}
\usepackage[a4paper,margin=3cm]{geometry}
\usepackage{xcolor}
\usepackage[colorlinks=true,linkcolor=blue!50!black,citecolor=green!40!black,urlcolor=blue!50!black]{hyperref}

\numberwithin{equation}{section}
\makeatletter
\def\@settitle{\begin{center}%
  \normalfont\LARGE\baselineskip21\p@\relax
  \@title
\end{center}}
\def\@setauthors{%
  \begingroup
  \def\thanks{\protect\thanks@warning}%
  \trivlist
  \centering\large\@topsep24\p@\relax
  \advance\@topsep by -\baselineskip
  \item\relax
  \nxandlist{\unskip,~}%
    {\unskip{} and~}{\unskip{} and~}\authors
  \def\\{\protect\linebreak}%
  \authors
  \endtrivlist
  \endgroup
}
\def\section{\@startsection{section}{1}%
  \z@{3.5ex\@plus1ex\@minus.2ex}{2.3ex\@plus.2ex}%
  {\normalfont\large\bfseries\raggedright}}
\def\subsection{\@startsection{subsection}{2}%
  \z@{3.25ex\@plus1ex\@minus.2ex}{1.5ex\@plus.2ex}%
  {\normalfont\normalsize\bfseries\raggedright}}
\def\subsubsection{\@startsection{subsubsection}{3}%
  \z@{3.25ex\@plus1ex\@minus.2ex}{1.5ex\@plus.2ex}%
  {\normalfont\normalsize\bfseries\raggedright}}
\newcommand{\abstractheading}[1]{%
  \par\addvspace{\baselineskip}%
  {\centering\normalfont\small\bfseries #1\par}%
  \nobreak\smallskip\noindent\ignorespaces}
\renewenvironment{abstract}{%
  \global\setbox\abstractbox=\vtop\bgroup
  \normalfont\small
  \list{}{\leftmargin2.5em\rightmargin2.5em
    \listparindent1em\itemindent1em\parsep\z@}
  \item\relax
  \abstractheading{Abstract}%
}{\endlist\egroup}
\def\@tocwriteb#1#2#3{%
  \addcontentsline{toc}{#2}{%
    \protect#1{\csname#2name\endcsname}{\@secnumber}{#3}}}
\def\@dotsep{4.5}
\renewcommand{\tocsection}[3]{%
  \@ifnotempty{#2}{\numberline{#2}}#3}

\renewcommand{\l@section}[2]{%
  \ifnum\c@tocdepth>\z@
    \addpenalty\@secpenalty\addvspace{1em\@plus1pt}%
    \begingroup
      \bfseries\def\@dotsep{10000}%
      \@dottedtocline{1}{0em}{1.5em}{#1}{#2}%
    \endgroup
  \fi}
\renewcommand{\l@subsection}{\@dottedtocline{2}{1.5em}{2.3em}}
\renewcommand{\l@subsubsection}{\@dottedtocline{3}{3.8em}{3.2em}}
\renewcommand{\tableofcontents}{%
  \@startsection{}\@M\z@{3.5ex\@plus1ex\@minus.2ex}%
    {2.3ex\@plus.2ex}{\normalfont\large\bfseries\raggedright}{\contentsname}%
  \begingroup\small
  \makeatletter\@input{\jobname.toc}%
  \if@filesw
    \newwrite\tf@toc
    \immediate\openout\tf@toc\jobname.toc\relax
  \fi
  \endgroup
  \par\addvspace{2em}}
\makeatother
\newtheorem{theorem}{Theorem}[section]
\newtheorem{proposition}[theorem]{Proposition}
\newtheorem{lemma}[theorem]{Lemma}
\newtheorem{corollary}[theorem]{Corollary}
\theoremstyle{definition}
\newtheorem{definition}[theorem]{Definition}

\theoremstyle{remark}
\newtheorem{remark}[theorem]{Remark}

\newcommand{\R}{\mathbb{R}}
\newcommand{\Hy}{\mathbb{H}}
\newcommand{\dd}{\,\mathrm{d}}
\DeclareMathOperator{\Sec}{Sec}

\title[Non-uniqueness classes for the heat equation with density]{Non-uniqueness classes for the heat equation with density on model manifolds}

\author{Alexander Grigor'yan}

\address{\hbox{\parbox{5.7in}{\medskip \noindent{Alexander Grigor'yan, \\Facult\"at f\"ur Mathematik, \\Universit\"at Bielefeld, 33501, Bielefeld, Germany \\ [3pt] \emph{E-mail address: }{\tt grigor@math.uni-bielefeld.de}}}}}

\author{Giulia Meglioli}

\address{\hbox{\parbox{5.7in}{\medskip \noindent{Giulia Meglioli, \\Dipartimento di Matematica, \\Politecnico di Milano, \\Piazza Leonardo da Vinci 32, 20133, Milano, Italy  \\ [3pt] \emph{E-mail address: }{\tt giulia.meglioli@polimi.it}}}}}

\author{Fabio Punzo}

\address{\hbox{\parbox{5.7in}{\medskip \noindent{Fabio Punzo, \\Dipartimento di Matematica, \\Politecnico di Milano, \\Piazza Leonardo da Vinci 32, 20133, Milano, Italy \\ [3pt] \emph{E-mail address: }{\tt fabio.punzo@polimi.it}}}}}

\begin{document}

\begin{abstract}
We study the optimality of weighted uniqueness classes for the Cauchy problem
\[
\rho(x)\partial_t u=\Delta u,\qquad u(\cdot,0)=0,
\]
on model manifolds with a radial density $\rho$. Grigor'yan, Meglioli and Roncoroni proved uniqueness in $L^2_{e^{-\psi}}$ under integral conditions on $\psi$ depending on $\rho$. Keeping the geometry and the density fixed, we construct nontrivial solutions in weighted spaces lying just outside these classes.
The proofs combine a conformal change of metric with a Tychonoff-type construction. The applications establish optimality of the exponents in the weights defining the uniqueness classes, within power and logarithmic scales. They cover suitable polynomial models, including $\R^N$, with power densities $\rho=r^{-a}$, $0\le a\le2$ and logarithmically corrected densities $\rho=r^{-2}(\log r)^{-\gamma}$, $0\le\gamma\le1$; hyperbolic space with power densities for $0\le a\le1$; and unit density on models with radial sectional curvature satisfying $-C(1+r)^2\le\Sec_{\rm rad}\le0$.

\abstractheading{R\'esum\'e}
Nous \'etudions l'optimalit\'e des classes d'unicit\'e pond\'er\'ees pour le probl\`eme de Cauchy
\[
\rho(x)\partial_t u=\Delta u,\qquad u(\cdot,0)=0,
\]
sur des vari\'et\'es mod\`eles munies d'une densit\'e radiale $\rho$. Grigor'yan, Meglioli et Roncoroni ont \'etabli l'unicit\'e dans $L^2_{e^{-\psi}}$ sous des conditions int\'egrales sur $\psi$ d\'ependant de $\rho$. En gardant la g\'eom\'etrie et la densit\'e fix\'ees, nous construisons des solutions non triviales dans des espaces pond\'er\'es situ\'es juste au-del\`a de ces classes.
Les d\'emonstrations combinent un changement conforme de m\'etrique et une construction de type Tychonoff. Les applications \'etablissent l'optimalit\'e des exposants des poids d\'efinissant les classes d'unicit\'e, dans les \'echelles de puissances et logarithmiques. Elles concernent certains mod\`eles polynomiaux, dont $\R^N$, avec des densit\'es de puissance $\rho=r^{-a}$, $0\le a\le2$ et des densit\'es avec correction logarithmique $\rho=r^{-2}(\log r)^{-\gamma}$, $0\le\gamma\le1$ ; l'espace hyperbolique avec des densit\'es de puissance pour $0\le a\le1$ ; ainsi que la densit\'e unit\'e sur des mod\`eles dont la courbure sectionnelle radiale satisfait $-C(1+r)^2\le\Sec_{\rm rad}\le0$.
\end{abstract}

\maketitle

\tableofcontents
\section{Introduction}

Let $(M,g)$ be a complete noncompact Riemannian manifold of dimension $N\ge2$, let $T>0$ and let $\rho\in C^\infty(M)$ be positive. We consider the Cauchy problem
\begin{equation}\label{eq:cauchy}
\begin{cases}
\rho(x)\,\partial_t u=\Delta u & \text{in } M\times(0,T],\\
u=0 & \text{on } M\times\{0\},
\end{cases}
\end{equation}
where $\rho$ is a smooth, positive and radial function in $M$. We study the growth restrictions at infinity that ensure uniqueness and ask whether the weighted classes obtained under these restrictions can be enlarged.

Even in the Euclidean case $M=\R^N$ and $\rho\equiv1$, uniqueness fails if no restriction is imposed on the growth of the solution. Tychonoff constructed nontrivial solutions with zero initial datum in \cite{Tyc35}, while T\"acklind characterized uniqueness classes defined by pointwise growth conditions in \cite{Tac36}. Extensions of the uniqueness theory to more general parabolic equations were developed in \cite{Fri59,AB66}; see also \cite{Fer03} for conditions that allow additional growth as $t\downarrow0$ and \cite{Fri64} for the classical parabolic theory.

On noncompact Riemannian manifolds, uniqueness also depends on the geometry at infinity. Uniqueness among bounded solutions is closely related to conservation of the heat semigroup and stochastic completeness; see \cite{Gaf59,Gri87,Hsu89}. The analytic study of the heat equation on manifolds and the use of integral maximum principles were developed in \cite{Gri92,Gri94}. General accounts of the relations between volume growth, non-explosion and uniqueness are given in \cite{Gri99,Gri09}, while the weighted setting is treated in \cite{Gri06,GM13}. T\"acklind-type uniqueness conditions on manifolds and their relation to uniqueness for nonnegative solutions were studied in \cite{IM01}. Uniqueness in weighted Lebesgue spaces for the heat equation on complete Riemannian manifolds was established in \cite{Pun15}.

For equations degenerating at infinity, the admissible growth of a solution depends on the coefficients of the operator. The Cauchy problem in this setting was studied in \cite{Smi68}. Furthermore, in \cite{EKP00}, the authors investigated uniqueness classes and their sharpness for parabolic equations with density in the Euclidean setting. The role of conditions at infinity for bounded solutions was examined in \cite{KKT98,PT05,KPT08,KP15}. More general criteria for uniqueness and nonuniqueness of degenerate elliptic and parabolic problems were obtained in \cite{PPT08}; applications to equations with singular coefficients on hyperbolic space were given in \cite{PPT11}. For related uniqueness results under weighted integral conditions, including problems in bounded domains without prescribed boundary values, we refer to \cite{Pun13,Pun19,NP22}.

A conformal approach to uniqueness for the heat equation with density on manifolds was developed in \cite{GMR}. For $p>1$, that work gives uniqueness in spaces $L^p_{e^{-\psi}}$ under integral conditions relating the weight $\psi$ to the behaviour of $\rho$ at infinity. Writing $r$ for the Riemannian distance from a fixed point, if $\rho$ is comparable with $(1+r)^{-a}$ and $0\le a<2$, uniqueness follows from
\begin{equation}\label{eq:GMR-a-intro}
\int^\infty\frac{r^{1-a}}{\psi(r)}\,\dd r=+\infty.
\end{equation}
For the critical density $\rho\asymp(1+r)^{-2}$, the corresponding condition is
\begin{equation}\label{eq:GMR-2-intro}
\int^\infty\frac{\log r}{r\,\psi(r)}\,\dd r=+\infty.
\end{equation}
Thus the distinguished exponents in the weights are $2-a$ in the power scale for $a<2$ and $2$ in the logarithmic scale for $a=2$. The influence of a potential on weighted integral conditions for uniqueness on manifolds has also been investigated in \cite{Pun26}.

\subsection{Outline of our results}
The purpose of the present paper is to investigate the sharpness of the weighted uniqueness classes in \eqref{eq:GMR-a-intro}, \eqref{eq:GMR-2-intro} while keeping both the geometry and the density fixed. This differs from the sharpness analysis in \cite[Sections~6--7]{GMR}, where the density is allowed to cross a threshold beyond which nonuniqueness already occurs among bounded solutions. Here we work in regimes where bounded solutions are unique and construct nontrivial solutions with zero initial datum in larger weighted classes. Our optimality statements concern the exponents in the weights defining the solution classes, within power and logarithmic scales.

Our constructions are carried out on model manifolds $M=M_f^N$ with smooth, positive, radial densities $\rho$. Through the paper, $r$ is the distance from the pole and $S(r)=f(r)^{N-1}$ is the radial volume density. We first prove general criteria for power densities $\rho(r)=r^{-a}$ outside a compact set. The assumptions consist of a radial non-explosion condition, a lower bound on radial growth and a weighted volume integrability condition. For each admissible model and each fixed density, we obtain nontrivial solutions in weighted spaces with weights
\[
\exp\big\{-K_\varepsilon(1+r)^{2-a+\varepsilon}\big\}
\qquad(0\le a<2)
\]
and
\[
\exp\big\{-K_\varepsilon(\log(e+r))^{2+\varepsilon}\big\}
\qquad(a=2),
\]
for every $\varepsilon>0$. Comparison with the uniqueness results of \cite{GMR} proves optimality of the exponents $2-a$ and $2$ in the respective scales.

For polynomial models with $S(r)=cr^\beta$ outside a compact set, where $c,\beta>0$, the subcritical result holds under the restriction $\beta>a-1$. In the critical case $a=2$, every $\beta>0$ is allowed. These results include the Euclidean space. We also consider models with
\[
S(r)=r^\beta e^{cr^q},\qquad c>0,\quad q>0.
\]
For power densities, our criterion applies when $0\le a<2$ and $q\le2-a$, including equality. On hyperbolic space, it gives the same optimal exponent $2-a$ for $0\le a\le1$. For unit density, we treat models whose radial sectional curvature satisfies
\[
-C_0(1+r)^2\le\Sec_{\rm rad}(r)\le0.
\]
The exponent defining the weighted uniqueness class is then $2$.

Beyond pure power densities, we consider
\[
\rho(r)=r^{-2}(\log r)^{-\gamma},\qquad 0\le\gamma\le1,
\]
on polynomial models with $\beta>1$. The exponent in the logarithmic weight defining the uniqueness class is $2-\gamma$ and our construction proves its optimality within the scale $(\log r)^p$. Finally, we extend the argument to manifolds with a compact core and finitely many model ends. We construct the solution on one end and correct it on the whole manifold. Under the stated assumptions on the ends, the same optimal exponent $2-a$ is obtained for power densities. For the broader study of heat diffusion on manifolds with ends, we refer to \cite{GS09}.

Although the results are stated in the original Riemannian distance, their proofs use a conformal change of metric. As in \cite{GMR}, the operator $\rho^{-1}\Delta$ is the weighted Laplacian associated with the metric $\widetilde g=\rho g$ and the measure $\dd\widetilde\mu=\rho\,\dd\mu$. On a model manifold with radial density, the conformal radial distance is
\[
s(r)=\int_0^r\sqrt{\rho(\tau)}\,\dd\tau.
\]
We assume
\[
\int_0^\infty\sqrt{\rho(r)}\dd r=\infty,
\]
which makes $\widetilde g$ complete and ensures that $s$ ranges over $[0,\infty)$; see Subsection~\ref{subsec:conformal}. For the power densities considered above, $s(r)\asymp r^{1-a/2}$ if $a<2$ and $s(r)\asymp\log r$ if $a=2$. The two critical weight scales therefore correspond to $s^2$. In this variable, the integral conditions \eqref{eq:GMR-a-intro} and \eqref{eq:GMR-2-intro} are equivalent to the classical condition
\[
\int^\infty\frac{s}{\widetilde\psi(s)}\,\dd s=+\infty,
\qquad \widetilde\psi(s)=\psi(r(s)).
\]

For radial solutions, the transformed equation is
\[
v_t=v_{ss}+B(s)v_s,\qquad
B(s)=\frac{\dd}{\dd s}\log m(s),\qquad
m(s)=f(r(s))^{N-1}\sqrt{\rho(r(s))}.
\]
We construct solutions by a Tychonoff-type series whose spatial coefficients are defined by recurrent integrals. Related recurrent-integral representations for one-dimensional parabolic equations with variable coefficients appear in \cite{KOT17}. A lower bound $B(s)\ge(d-1)/s$ for large $s$, with $d>0$, gives bounds on the coefficients and yields solutions growing at most like $\exp\{Cs^{2+\delta}\}$ for every $\delta>0$. The radial non-explosion test, originating in Feller's theory \cite{Fel52}, ensures that the constructed solutions are unbounded on every exterior region. They therefore cannot be cancelled by the bounded correction used to extend the construction to the whole manifold. Weighted volume integrability then gives membership in the required spaces. A separate construction handles constant drifts, including negative values, as needed for critical power densities on polynomial models. The final growth estimates are expressed in the original distance $r$.

The paper is organized as follows. Section~\ref{sec:prelim} contains the geometric notation, the conformal radial reduction and the known uniqueness results. Section~\ref{sec:general-results} states the general sharpness criteria for power densities in the original Riemannian distance. Section~\ref{sec:results} presents the results for specific geometries and densities. Section~\ref{sec:general-proofs} develops the auxiliary conformal construction and proves the general criteria. Section~\ref{sec:proofs} contains the proofs of the results stated in Section~\ref{sec:results}.

\section{Mathematical background}\label{sec:prelim}

We collect the geometric notation, the conformal reformulation of the equation and the known uniqueness results used below. Throughout the paper, $N\ge2$ and $T>0$. Unless otherwise stated, $\rho$ is a smooth, positive, radial density on a model manifold. For model manifolds, we work under the conformal completeness assumption \eqref{eq:GMR-complete} stated in the introduction and discussed in Subsection~\ref{subsec:conformal}.

\subsection{Model manifolds}
An $N$-dimensional model manifold $M_f^N$ is $\R^N$ endowed with a rotationally symmetric metric
\begin{equation*}
g=\dd r^2+f(r)^2\dd\theta^2,
\end{equation*}
where $r(x)=\operatorname{dist}_g(o,x)$ is the distance from the pole $o$ and $\dd\theta^2$ is the standard metric on $\mathbb S^{N-1}$. The function $f\in C^\infty([0,\infty))$ satisfies
\[
f(r)>0\quad(r>0),\qquad f'(0)=1,\qquad f^{(2k)}(0)=0\quad(k\ge0).
\]
We use the notation
\begin{equation*}
S(r)=f(r)^{N-1},\qquad h(r)=\frac{f'(r)}{f(r)}\quad(r>0).
\end{equation*}
Writing $\mu$ for the Riemannian volume measure and $\omega_{N-1}$ for the area of $\mathbb S^{N-1}$, we have
\[
\dd\mu=S(r)\dd r\dd\theta,\qquad
\mu(B_R(o))=\omega_{N-1}\int_0^R S(r)\dd r.
\]
In particular, $\omega_{N-1}S(r)$ is the area of the sphere of radius $r$. For a radial function $v=v(r)$, the Laplace--Beltrami operator is
\begin{equation}\label{eq:radial-lap}
\Delta v=v''+(N-1)h(r)v'=\frac1{S(r)}(S(r)v')'.
\end{equation}
The radial sectional curvature satisfies
\begin{equation}\label{eq:riccati}
\Sec_{\rm rad}=-\frac{f''}{f},\qquad h'+h^2=-\Sec_{\rm rad}.
\end{equation}
Euclidean space $\R^N$ and hyperbolic space $\Hy^N$ of curvature $-1$ correspond to $f(r)=r$ and $f(r)=\sinh r$, respectively.

\subsection{Conformal change of metric and radial reduction}\label{subsec:conformal}
Let $M=M_f^N$ and write $\rho=\rho(r)$. Following \cite{GMR}, we introduce the conformal metric and the measure
\[
\widetilde g=\rho g,\qquad \dd\widetilde\mu=\rho\dd\mu.
\]
The weighted Laplacian associated with $(\widetilde g,\widetilde\mu)$ is characterized by
\[
\int_M \varphi\widetilde\Delta u\dd\widetilde\mu
=-\int_M\widetilde g(\widetilde\nabla\varphi,\widetilde\nabla u)\dd\widetilde\mu
\qquad(\varphi\in C_c^\infty(M)).
\]
Since $\widetilde\nabla u=\rho^{-1}\nabla u$, the right-hand side equals $-\int_M g(\nabla\varphi,\nabla u)\dd\mu$. Thus
\[
\widetilde\Delta u=\frac1\rho\Delta u,
\]
and the equation $\rho u_t=\Delta u$ becomes $u_t=\widetilde\Delta u$.

\medskip
\noindent\emph{Radial distance and completeness.}
The radial distance from the pole in the conformal metric is
\begin{equation*}
s(r)=\int_0^r\sqrt{\rho(\tau)}\dd\tau.
\end{equation*}
Indeed, setting $r=r(s)$ for its inverse, we obtain
\[
\widetilde g=\dd s^2+\rho(r(s))f(r(s))^2\dd\theta^2.
\]
The inverse is defined for $0\le s<s_\infty$, where $s_\infty=\lim_{r\to\infty}s(r)$. In this radial setting, the metric $\widetilde g$ is complete if and only if
\begin{equation}\label{eq:GMR-complete}
\int_0^\infty\sqrt{\rho(r)}\dd r=\infty.
\end{equation}
In particular, this holds whenever $\rho(r)\ge c(1+r)^{-a}$ with $0\le a\le2$.

\medskip
\noindent\emph{Radial measure and drift.}
We set
\[
m(r)=S(r)\sqrt{\rho(r)},\qquad
V_\rho(r)=\int_0^r\rho(\tau)S(\tau)\dd\tau.
\]
As in the rest of the paper, we write $m(s)=m(r(s))$ and use the same convention for other radial quantities when the variable is clear. Changing variables gives
\[
\dd\widetilde\mu=m(s)\dd s\dd\theta,\qquad
\int_0^{s(r)}m(\eta)\dd\eta=V_\rho(r).
\]
We define the radial drift by
\begin{equation*}
B(s)=\frac{1}{\sqrt{\rho}}\left((N-1)h+\frac{\rho'}{2\rho}\right)\Big|_{r=r(s)},
\qquad 0<s<s_\infty,
\end{equation*}
where $\rho'$ denotes differentiation with respect to $r$.

\begin{lemma}\label{lem:reduction}
\begin{enumerate}[label=\textup{(\roman*)}]
\item Let $v=v(s,t)\in C^{2,1}$ and set $U(x,t)=v(s(r(x)),t)$ for $r(x)>0$. Then
\[
\frac1\rho\Delta U=v_{ss}+B(s)v_s.
\]
\item $\dfrac{\dd}{\dd s}\log m(s)=B(s)$; hence
\[
v_{ss}+Bv_s=\frac1m(mv_s)_s.
\]
\item For $0\le r_1<r$,
\[
\int_{s(r_1)}^{s(r)}\frac{1}{m(\xi)}\int_{s(r_1)}^\xi m(\eta)\dd\eta\dd\xi
=\int_{r_1}^r\frac1{S(\tau)}\int_{r_1}^\tau\rho(\sigma)S(\sigma)\dd\sigma\dd\tau.
\]
\end{enumerate}
\end{lemma}

\begin{proof}
(i) Since $\dd s/\dd r=\sqrt\rho$, we have $U_r=\sqrt\rho\,v_s$ and $U_{rr}=\rho v_{ss}+(\sqrt\rho)'v_s$. Substituting into \eqref{eq:radial-lap} and dividing by $\rho$ gives the identity.

(ii) Differentiate $\log m=\log S+\frac12\log\rho$ with respect to $s$, using $\dd/\dd s=\rho^{-1/2}\dd/\dd r$.

(iii) Use $\eta=s(\sigma)$ and $\xi=s(\tau)$, for which $m(\eta)\dd\eta=\rho(\sigma)S(\sigma)\dd\sigma$ and $\dd\xi/m(\xi)=\dd\tau/S(\tau)$.
\end{proof}

\begin{remark}\label{rem:conformal}
Up to the factor $\omega_{N-1}$, $m(s)$ is the weighted area of the conformal sphere of radius $s$ and $V_\rho(r)$ is the $\widetilde\mu$-volume of the ball of conformal radius $s(r)$. If \eqref{eq:GMR-complete} holds, the radial criterion for stochastic completeness of $(M,\widetilde g,\widetilde\mu)$ is
\[
\int_0^\infty\frac{V_\rho(r)}{S(r)}\dd r=\infty
\]
(see \cite[Example~3.15]{Gri06}). Lemma~\ref{lem:reduction}(iii) expresses this criterion in the two radial variables. This is the non-explosion condition used below.
\end{remark}

\subsection{Solutions and weighted spaces}
\begin{definition}\label{def:solution}
A function $u$ is a \emph{classical solution} of \eqref{eq:cauchy} if $u\in C^{2,1}(M\times(0,T])$, the equation $\rho u_t=\Delta u$ holds pointwise and
\begin{equation*}
\lim_{t\downarrow0}\int_K|u(x,t)|^2\dd\mu(x)=0
\qquad\text{for every compact }K\subset M.
\end{equation*}
\end{definition}
For a continuous function $\psi\colon[0,\infty)\to\R$, we write $u\in L^2_{e^{-\psi}}(M\times(0,T))$ if
\[
\int_0^T\!\!\int_M|u(x,t)|^2e^{-\psi(r(x))}\dd\mu(x)\dd t<\infty.
\]
These weighted spaces are always defined with respect to the original Riemannian measure $\mu$, as in \cite{GMR}.

\subsection{Known uniqueness results}
We recall the results of \cite{GMR} used in the geometric applications, specialized to model manifolds and $p=2$. Throughout this subsection, $M=M_f^N$ has infinite volume and $\rho$ is smooth, positive and radial.

\begin{theorem}[{\cite[Theorem~2.2]{GMR}}]\label{thm:GMR-a}
Let $0\le a<2$ and assume that, for some $c_1,c_2>0$,
\[
c_1(1+r)^{-a}\le\rho(r)\le c_2(1+r)^{-a}\qquad(r\ge0).
\]
Let $\psi$ be positive, increasing and continuous and assume that, for some $R_0>0$,
\begin{equation}\label{eq:GMR-a-thm}
\int_{R_0}^\infty\frac{r^{1-a}}{\psi(r)}\dd r=\infty.
\end{equation}
Every classical solution $u$ of \eqref{eq:cauchy} belonging to $L^2_{e^{-\psi}}(M\times(0,T))$ is identically zero.
\end{theorem}

\begin{theorem}[{\cite[Theorem~2.3]{GMR}}]\label{thm:GMR-2}
Assume that, for some $c_1,c_2>0$,
\[
c_1(1+r)^{-2}\le\rho(r)\le c_2(1+r)^{-2}\qquad(r\ge0).
\]
Let $\psi$ be positive, increasing and continuous and assume that, for some $R_0>1$,
\begin{equation}\label{eq:GMR-2-thm}
\int_{R_0}^\infty\frac{\log r}{r\psi(r)}\dd r=\infty.
\end{equation}
Every classical solution $u$ of \eqref{eq:cauchy} belonging to $L^2_{e^{-\psi}}(M\times(0,T))$ is identically zero.
\end{theorem}

The completeness condition \eqref{eq:GMR-complete} follows automatically from the density bounds in these two theorems. For the logarithmically corrected densities, we use the following radial specialization of the general criterion in \cite{GMR}.

\begin{theorem}[{\cite[Theorem~2.4]{GMR}, with $\rho_1=\rho_2=\rho$}]\label{thm:GMR-general}
Assume \eqref{eq:GMR-complete}. Let $\psi$ be positive, increasing and continuous on $[0,\infty)$ and continuously differentiable for large $r$. Suppose that, for some $R_0>0$ and all $r\ge R_0$,
\[
\psi(r)+\log\rho(r)>0,\qquad
\psi'(r)+\frac{\rho'(r)}{\rho(r)}\ge0,
\]
and
\[
\int_{R_0}^\infty
\frac{s(r)\sqrt{\rho(r)}}{\psi(r)+\log\rho(r)}\dd r=\infty.
\]
Every classical solution $u$ of \eqref{eq:cauchy} belonging to $L^2_{e^{-\psi}}(M\times(0,T))$ is identically zero.
\end{theorem}

\begin{remark}
\label{rem:GMR-in-s}
Suppose $c_1r^{-a}\le\rho(r)\le c_2r^{-a}$ for large $r$, where $0\le a\le2$ and set $\widetilde\psi(s)=\psi(r(s))$. Then
\[
s(r)\asymp r^{1-a/2}\quad(a<2),\qquad
s(r)\asymp\log r\quad(a=2).
\]
Changing variables in \eqref{eq:GMR-a-thm} and \eqref{eq:GMR-2-thm} shows that both conditions are equivalent to
\begin{equation*}
\int^\infty\frac{s}{\widetilde\psi(s)}\dd s=\infty.
\end{equation*}
Thus the critical weights $\psi(r)\asymp r^{2-a}$ for $a<2$ and $\psi(r)\asymp(\log r)^2$ for $a=2$ correspond to the same scale $\widetilde\psi(s)\asymp s^2$ in the conformal distance.
\end{remark}

\section{General criteria in the original distance}\label{sec:general-results}

%

In this section we give general criteria for uniqueness and non-uniqueness results in the case of power densities $\rho$ of the form
$$
\rho(r)=r^{-a}\quad a\ge0\,.
$$
In the next theorem we consider the subcritical case $0\le a<2$.

\begin{theorem}
\label{thm:sharp}
Let $M=M_f^N$ have infinite volume and write $S=f^{N-1}$.
Let $0\le a<2$ and assume that, for some $R_0>0$,
\[
\rho(r)=r^{-a}\qquad\text{for }r\ge R_0.
\]
Suppose that the following conditions hold.
\begin{itemize}
\item \emph{Non-explosion:}
\begin{equation}\label{eq:sharp-feller-r}
\int_{R_0}^\infty
\frac{1}{S(r)}
\left(\int_{R_0}^r \tau^{-a}S(\tau)\dd\tau\right)
\dd r=\infty.
\end{equation}

\item \emph{Lower bound on radial growth:}
\begin{equation}\label{eq:sharp-drift-r}
\liminf_{r\to\infty}
\left(r\frac{S'(r)}{S(r)}+1-a\right)>0.
\end{equation}

\item \emph{Weighted volume integrability:}
for every $c>0$ and $\varepsilon>0$,
\begin{equation}\label{eq:sharp-volume-r}
\int_{R_0}^\infty
S(r)\exp\{-c r^{2-a+\varepsilon}\}\dd r<\infty.
\end{equation}
\end{itemize}
Then:
\begin{enumerate}[label=\textup{(\alph*)}]
\item \emph{Uniqueness}
(from \cite[Theorem~2.2]{GMR}).
For every $C>0$, every classical solution $u$ of
\eqref{eq:cauchy} satisfying
\[
\int_0^T\!\!\int_M |u(x,t)|^2
\exp\{-C(1+r(x))^{2-a}\}\dd\mu(x)\dd t<\infty
\]
is identically zero.

\item \emph{Nonuniqueness.}
For every $\varepsilon>0$, there exist $C_\varepsilon,K_\varepsilon>0$
and a nontrivial classical solution $u$ of \eqref{eq:cauchy} such that
\begin{equation}\label{eq:growth-original-subcritical}
|u(x,t)|\le C_\varepsilon
\exp\{C_\varepsilon(1+r(x))^{2-a+\varepsilon}\}
\qquad\text{in }M\times(0,T)
\end{equation}
and
\[
\int_0^T\!\!\int_M |u(x,t)|^2
\exp\{-K_\varepsilon(1+r(x))^{2-a+\varepsilon}\}
\dd\mu(x)\dd t<\infty.
\]
\end{enumerate}
Thus the exponent $2-a$ in the weight defining the uniqueness
class is optimal within the power scale.
\end{theorem}

In the next theorem we consider the critical case $a=2$.

\begin{theorem}
\label{thm:sharp-critical}
Let $M=M_f^N$ have infinite volume and write $S=f^{N-1}$.
Assume that, for some $R_0>1$,
\[
\rho(r)=r^{-2}\qquad\text{for }r\ge R_0.
\]
Suppose that the following conditions hold.
\begin{itemize}
\item \emph{Non-explosion:}
\begin{equation}\label{eq:sharp-feller-r-critical}
\int_{R_0}^\infty
\frac{1}{S(r)}
\left(\int_{R_0}^r \tau^{-2}S(\tau)\dd\tau\right)
\dd r=\infty.
\end{equation}

\item \emph{Radial growth:} either
\begin{equation}\label{eq:sharp-drift-r-critical}
\liminf_{r\to\infty}
(\log r)\left(r\frac{S'(r)}{S(r)}-1\right)>-1,
\end{equation}
or there exist $c_0>0$ and $\beta_0\in\mathbb R$ such that
\begin{equation}\label{eq:sharp-power-critical}
S(r)=c_0r^{\beta_0}
\qquad\text{for all sufficiently large }r.
\end{equation}

\item \emph{Weighted volume integrability:}
for every $c>0$ and $\varepsilon>0$,
\begin{equation}\label{eq:sharp-volume-r-critical}
\int_{R_0}^\infty
S(r)\exp\{-c(\log r)^{2+\varepsilon}\}\dd r<\infty.
\end{equation}
\end{itemize}
Then:
\begin{enumerate}[label=\textup{(\alph*)}]
\item \emph{Uniqueness}
(from \cite[Theorem~2.3]{GMR}).
For every $C>0$, every classical solution $u$ of
\eqref{eq:cauchy} satisfying
\[
\int_0^T\!\!\int_M |u(x,t)|^2
\exp\{-C(\log(e+r(x)))^2\}\dd\mu(x)\dd t<\infty
\]
is identically zero.

\item \emph{Nonuniqueness.}
For every $\varepsilon>0$, there exist $C_\varepsilon,K_\varepsilon>0$
and a nontrivial classical solution $u$ of \eqref{eq:cauchy} such that
\begin{equation}\label{eq:growth-original-critical}
|u(x,t)|\le C_\varepsilon
\exp\{C_\varepsilon(\log(e+r(x)))^{2+\varepsilon}\}
\qquad\text{in }M\times(0,T)
\end{equation}
and
\[
\int_0^T\!\!\int_M |u(x,t)|^2
\exp\{-K_\varepsilon(\log(e+r(x)))^{2+\varepsilon}\}
\dd\mu(x)\dd t<\infty.
\]
\end{enumerate}
Thus the exponent $2$ in the weight defining the uniqueness
class is optimal within the logarithmic scale.
\end{theorem}

\section{Sharpness results for specific geometries and densities}\label{sec:results}


In this section, we apply the criteria of Section~\ref{sec:general-results} to power densities on specific models. Furthermore, we treat logarithmically corrected densities on polynomial models. Each result states uniqueness in a weighted class and nonuniqueness when the exponent in the weight is increased. The uniqueness statements follow from \cite{GMR}.


\subsection{Polynomial models}

We now consider models for which $S=f^{N-1}$ is a power of $r$
outside a compact set. We begin with subcritical densities.

\begin{theorem}
\label{thm:poly}
Let $0\le a<2$. Assume that, for some $R_0>0$,
$c>0$ and $\beta>0$,
\[
f(r)^{N-1}=c r^\beta,\qquad
\rho(r)=r^{-a}
\qquad\text{for }r\ge R_0,
\]
and suppose that
\[
\beta>a-1.
\]
Then:
\begin{enumerate}[label=\textup{(\alph*)}]
\item \emph{Uniqueness}
(from \cite[Theorem~2.2]{GMR}).
For every $C>0$, every classical solution $u$ of
\eqref{eq:cauchy} satisfying
\[
\int_0^T\!\!\int_M |u(x,t)|^2
\exp\{-C(1+r(x))^{2-a}\}\dd\mu(x)\dd t<\infty
\]
is identically zero.

\item \emph{Nonuniqueness.}
For every $\varepsilon>0$, there exist $K_\varepsilon>0$
and a nontrivial classical solution $u$ of \eqref{eq:cauchy}
such that
\[
\int_0^T\!\!\int_M |u(x,t)|^2
\exp\{-K_\varepsilon(1+r(x))^{2-a+\varepsilon}\}
\dd\mu(x)\dd t<\infty.
\]
\end{enumerate}
Thus the exponent $2-a$ in the weight defining the uniqueness
class is optimal within the power scale.
\end{theorem}

For the critical density, no additional restriction
on $\beta>0$ is needed.

\begin{theorem}
\label{thm:poly-critical}
Assume that, for some $R_0>1$, $c>0$ and $\beta>0$,
\[
f(r)^{N-1}=c r^\beta,\qquad
\rho(r)=r^{-2}
\qquad\text{for }r\ge R_0.
\]
Then:
\begin{enumerate}[label=\textup{(\alph*)}]
\item \emph{Uniqueness}
(from \cite[Theorem~2.3]{GMR}).
For every $C>0$, every classical solution $u$ of
\eqref{eq:cauchy} satisfying
\[
\int_0^T\!\!\int_M |u(x,t)|^2
\exp\{-C(\log(e+r(x)))^2\}\dd\mu(x)\dd t<\infty
\]
is identically zero.

\item \emph{Nonuniqueness.}
For every $\varepsilon>0$, there exist $K_\varepsilon>0$
and a nontrivial classical solution $u$ of \eqref{eq:cauchy}
such that
\[
\int_0^T\!\!\int_M |u(x,t)|^2
\exp\{-K_\varepsilon(\log(e+r(x)))^{2+\varepsilon}\}
\dd\mu(x)\dd t<\infty.
\]
\end{enumerate}
Thus the exponent $2$ in the weight defining the uniqueness
class is optimal within the logarithmic scale.
\end{theorem}

\begin{remark}
The restriction $\beta>a-1$ in Theorem~\ref{thm:poly}
is precisely condition \eqref{eq:sharp-drift-r},
since $rS'/S=\beta$.
For $M=\R^N$, we have $\beta=N-1$, so this restriction
holds for every $0\le a<2$.
\end{remark}

\subsubsection{Logarithmically corrected densities}

We next consider logarithmic corrections to the critical
power density on polynomial models.

\begin{theorem}
\label{thm:log}
Let $0\le\gamma\le1$. Assume that, for some $R_0>e$,
$c>0$ and $\beta>1$,
\[
f(r)^{N-1}=c r^\beta,\qquad
\rho(r)=r^{-2}(\log r)^{-\gamma}
\qquad\text{for }r\ge R_0.
\]
Then:
\begin{enumerate}[label=\textup{(\alph*)}]
\item \emph{Uniqueness}
(from \cite[Theorem~2.4]{GMR}).
Let $C>0$ if $\gamma<1$ and $C>2$ if $\gamma=1$.
Every classical solution $u$ of \eqref{eq:cauchy} satisfying
\[
\int_0^T\!\!\int_M|u(x,t)|^2
\exp\{-C(\log(e+r(x)))^{2-\gamma}\}
\dd\mu(x)\dd t<\infty
\]
is identically zero.

\item \emph{Nonuniqueness.}
For every $\varepsilon>0$, there exist $K_\varepsilon>0$
and a nontrivial classical solution $u$ of \eqref{eq:cauchy}
such that
\[
\int_0^T\!\!\int_M|u(x,t)|^2
\exp\{-K_\varepsilon
(\log(e+r(x)))^{2-\gamma+\varepsilon}\}
\dd\mu(x)\dd t<\infty.
\]
\end{enumerate}
Thus the exponent $2-\gamma$ in the weight defining the
uniqueness class is optimal within the logarithmic scale.
\end{theorem}

\begin{remark}
For $\gamma=0$, this is Theorem~\ref{thm:poly-critical}
with $\beta>1$.
The critical weight $(\log r)^{2-\gamma}$ is comparable
to $s(r)^2$ for large $r$.
The restriction $\gamma\le1$ is precisely the non-explosion
range, since
\[
\frac{V_\rho(r)}{S(r)}
\sim\frac{1}{(\beta-1)r(\log r)^\gamma}.
\]
\end{remark}

\subsection{Euclidean space}

Taking $f(r)=r$ in the preceding results gives the following
corollaries. We first state the subcritical case.

\begin{corollary}
\label{cor:euclid}
Let $0\le a<2$ and let $\rho\in C^\infty(\R^N)$
be positive and radial. Assume that, for some $R_0>0$,
\[
\rho(x)=|x|^{-a}\qquad\text{for }|x|\ge R_0.
\]
Then:
\begin{enumerate}[label=\textup{(\alph*)}]
\item \emph{Uniqueness}
(from \cite[Theorem~2.2]{GMR}).
For every $C>0$, every classical solution $u$ of
\eqref{eq:cauchy} satisfying
\[
\int_0^T\!\!\int_{\R^N}|u(x,t)|^2
\exp\{-C(1+|x|)^{2-a}\}\dd x\dd t<\infty
\]
is identically zero.

\item \emph{Nonuniqueness.}
For every $\varepsilon>0$, there exist $K_\varepsilon>0$
and a nontrivial classical solution $u$ of \eqref{eq:cauchy}
such that
\[
\int_0^T\!\!\int_{\R^N}|u(x,t)|^2
\exp\{-K_\varepsilon(1+|x|)^{2-a+\varepsilon}\}
\dd x\dd t<\infty.
\]
\end{enumerate}
Thus the exponent $2-a$ in the weight defining the uniqueness
class is optimal within the power scale.
\end{corollary}

We next state the critical case.

\begin{corollary}
\label{cor:euclid-critical}
Let $\rho\in C^\infty(\R^N)$ be positive and radial.
Assume that, for some $R_0>1$,
\[
\rho(x)=|x|^{-2}\qquad\text{for }|x|\ge R_0.
\]
Then:
\begin{enumerate}[label=\textup{(\alph*)}]
\item \emph{Uniqueness}
(from \cite[Theorem~2.3]{GMR}).
For every $C>0$, every classical solution $u$ of
\eqref{eq:cauchy} satisfying
\[
\int_0^T\!\!\int_{\R^N}|u(x,t)|^2
\exp\{-C(\log(e+|x|))^2\}\dd x\dd t<\infty
\]
is identically zero.

\item \emph{Nonuniqueness.}
For every $\varepsilon>0$, there exist $K_\varepsilon>0$
and a nontrivial classical solution $u$ of \eqref{eq:cauchy}
such that
\[
\int_0^T\!\!\int_{\R^N}|u(x,t)|^2
\exp\{-K_\varepsilon(\log(e+|x|))^{2+\varepsilon}\}
\dd x\dd t<\infty.
\]
\end{enumerate}
Thus the exponent $2$ in the weight defining the uniqueness
class is optimal within the logarithmic scale.
\end{corollary}


\subsection{Models with exponential radial growth}

The next example allows a polynomial factor in front of an exponential radial volume density. 

\begin{theorem}\label{thm:exponential}
Let $M=M_f^N$ and let $\rho$ be a smooth, positive, radial density. Assume that, for some $R_0>0$,
\begin{equation*}
S(r)=r^\beta e^{cr^q},\qquad \rho(r)=r^{-a}
\qquad(r\ge R_0),
\end{equation*}
where $\beta\in\R$, $c>0$, $0\le a<2$ and $0<q\le2-a$. Then:
\begin{enumerate}[label=\textup{(\alph*)}]
\item \emph{Uniqueness} (from \cite[Theorem~2.2]{GMR}).
For every $C>0$, every classical solution $u$ of \eqref{eq:cauchy} satisfying
\[
\int_0^T\!\!\int_M |u(x,t)|^2
e^{-C(1+r(x))^{2-a}}\dd\mu(x)\dd t<\infty
\]
is identically zero.
\item \emph{Nonuniqueness.}
For every $\varepsilon>0$, there exist $K_\varepsilon>0$ and a nontrivial classical solution $u$ of \eqref{eq:cauchy} such that
\[
\int_0^T\!\!\int_M |u(x,t)|^2
e^{-K_\varepsilon(1+r(x))^{2-a+\varepsilon}}\dd\mu(x)\dd t<\infty.
\]
\end{enumerate}
Thus the exponent $2-a$ defining the weighted uniqueness class is optimal within the power scale, including when $q=2-a$.
\end{theorem}

\subsection{Hyperbolic space}

On hyperbolic space, the result below concerns subcritical power densities with $0\le a\le1$. The critical density $a=2$ is outside the non-explosion regime; see Remark~\ref{rem:hyp-threshold}.

\begin{theorem}
\label{thm:hyp}
Let $M=\Hy^N$ and $0\le a\le1$.
Assume that, for some $R_0>0$,
\[
\rho(r)=r^{-a}\qquad\text{for }r\ge R_0.
\]
Then:
\begin{enumerate}[label=\textup{(\alph*)}]
\item \emph{Uniqueness}
(from \cite[Theorem~2.2]{GMR}).
For every $C>0$, every classical solution $u$ of
\eqref{eq:cauchy} satisfying
\[
\int_0^T\!\!\int_M|u(x,t)|^2
\exp\{-C(1+r(x))^{2-a}\}\dd\mu(x)\dd t<\infty
\]
is identically zero.

\item \emph{Nonuniqueness.}
For every $\varepsilon>0$, there exist $K_\varepsilon>0$
and a nontrivial classical solution $u$ of \eqref{eq:cauchy}
such that
\[
\int_0^T\!\!\int_M|u(x,t)|^2
\exp\{-K_\varepsilon(1+r(x))^{2-a+\varepsilon}\}
\dd\mu(x)\dd t<\infty.
\]
\end{enumerate}
Thus the exponent $2-a$ in the weight defining the uniqueness
class is optimal within the power scale.
\end{theorem}

\begin{remark}\label{rem:hyp-threshold}
On $\Hy^N$,
\[
\frac{V_\rho(r)}{S(r)}
\sim\frac{r^{-a}}{N-1}.
\]
Hence the non-explosion condition
\eqref{eq:sharp-feller-r} holds if and only if $a\le1$.
For $1<a\le2$, nonuniqueness already occurs among bounded
solutions; see Remark~\ref{rem:H3-fails}.
\end{remark}

\subsection{Models with controlled radial curvature}

We conclude the applications for power densities with unit density on models with nonpositive radial sectional curvature. Here $\rho\equiv1$ corresponds to the subcritical exponent $a=0$.

\begin{theorem}
\label{thm:curv}
Let $\rho\equiv1$. Assume that, for some $C_0\ge0$,
\[
-C_0(1+r)^2\le\Sec_{\rm rad}(r)\le0
\qquad\text{for all }r\ge0.
\]
Then:
\begin{enumerate}[label=\textup{(\alph*)}]
\item \emph{Uniqueness}
(from \cite[Theorem~2.2, with $a=0$]{GMR}).
For every $C>0$, every classical solution $u$ of
\eqref{eq:cauchy} satisfying
\[
\int_0^T\!\!\int_M|u(x,t)|^2
\exp\{-C(1+r(x))^2\}\dd\mu(x)\dd t<\infty
\]
is identically zero.

\item \emph{Nonuniqueness.}
For every $\varepsilon>0$, there exist $K_\varepsilon>0$
and a nontrivial classical solution $u$ of \eqref{eq:cauchy}
such that
\[
\int_0^T\!\!\int_M|u(x,t)|^2
\exp\{-K_\varepsilon(1+r(x))^{2+\varepsilon}\}
\dd\mu(x)\dd t<\infty.
\]
\end{enumerate}
Thus the exponent $2$ in the weight defining the uniqueness
class is optimal within the power scale.
\end{theorem}

\begin{remark}
Theorem~\ref{thm:curv} includes $\R^N$, $\Hy^N$
and models such as $f(r)=r e^{cr^2}$, $c>0$, for which
\[
\Sec_{\rm rad}(r)=-(6c+4c^2r^2).
\]
\end{remark}


\subsection{Manifolds with finitely many model ends}

We now allow a compact core with finitely many model ends. The manifold need not have a pole and the density is required to be radial only on each end.

\begin{theorem}\label{thm:ends}
Let $(M,g)$ be a connected, complete, noncompact Riemannian manifold of infinite volume. Suppose that there is a compact domain $K\subset M$ with smooth boundary such that $M\setminus K$ is the disjoint union of finitely many ends $E_1,\ldots,E_\ell$, with
\[
E_j\simeq(R_0,\infty)\times\mathbb S^{N-1},\qquad
g|_{E_j}=\dd r_j^2+f_j(r_j)^2\dd\theta^2.
\]
Write $S_j=f_j^{N-1}$ and fix $o\in K$. In this theorem, $R(x)=\operatorname{dist}_g(o,x)$ denotes the global distance, while $r_j$ is the radial coordinate on $E_j$.
Let $0\le a<2$ and let $\rho\in C^\infty(M)$ be positive, with
\[
\rho(x)=r_j(x)^{-a}\qquad(x\in E_j).
\]
Assume that, for every $j=1,\ldots,\ell$,
\begin{equation}\label{eq:ends-feller}
\int_{R_0}^\infty\frac{1}{S_j(r)}
\int_{R_0}^r\tau^{-a}S_j(\tau)\dd\tau\dd r=\infty,
\end{equation}
\begin{equation}\label{eq:ends-drift}
\liminf_{r\to\infty}\left(r\frac{S_j'(r)}{S_j(r)}+1-a\right)>0,
\end{equation}
and for every $c>0$ and $\varepsilon>0$,
\begin{equation}\label{eq:ends-volume}
\int_{R_0}^\infty S_j(r)e^{-cr^{2-a+\varepsilon}}\dd r<\infty.
\end{equation}
Then:
\begin{enumerate}[label=\textup{(\alph*)}]
\item \emph{Uniqueness} (from \cite[Theorem~2.2]{GMR}).
For every $C>0$, every classical solution $u$ of \eqref{eq:cauchy} satisfying
\[
\int_0^T\!\!\int_M|u(x,t)|^2
e^{-C(1+R(x))^{2-a}}\dd\mu(x)\dd t<\infty
\]
is identically zero.
\item \emph{Nonuniqueness.}
For every $\varepsilon>0$, there exist $K_\varepsilon>0$ and a nontrivial classical solution $u$ of \eqref{eq:cauchy} such that
\[
\int_0^T\!\!\int_M|u(x,t)|^2
e^{-K_\varepsilon(1+R(x))^{2-a+\varepsilon}}\dd\mu(x)\dd t<\infty.
\]
\end{enumerate}
Thus the exponent $2-a$ defining the weighted uniqueness class remains optimal on these manifolds.
\end{theorem}

For example, one may join two model ends through a compact core, with
\[
S_1(r)=r^{\beta_1}e^{c_1r^{q_1}},\qquad
S_2(r)=r^{\beta_2}e^{c_2r^{q_2}},\qquad
\rho|_{E_j}=r_j^{-a},
\]
where $c_1,c_2>0$, $\beta_1,\beta_2\in\R$ and $0<q_1,q_2\le2-a$. The two ends may have different growth rates. The verification in the proof of Theorem~\ref{thm:exponential} applies to each end, so Theorem~\ref{thm:ends} gives the same optimal exponent $2-a$.

\section{Proofs of the general results}\label{sec:general-proofs}\label{sec:conformal-results}

We prove Theorems~\ref{thm:sharp} and~\ref{thm:sharp-critical}. We first state an auxiliary construction in the conformal variable, then prove it by a one-dimensional Tychonoff series and a bounded correction. We finally express the resulting bounds in the original distance $r$.

\subsection{An auxiliary construction in the conformal variable}

In this subsection, $M=M_f^N$ is a model manifold and $\rho$ is a smooth, positive, radial density.
We use the notation of Subsection~\ref{subsec:conformal}; in particular,
\[
s(r)=\int_0^r\sqrt{\rho(\tau)}\dd\tau,
\qquad m(r)=S(r)\sqrt{\rho(r)},
\qquad V_\rho(r)=\int_0^r\rho(\tau)S(\tau)\dd\tau.
\]
When $s(r)\to\infty$, we also write $m(s)=m(r(s))$ and $B(s)=(\log m(s))'$. 

For the auxiliary construction, we use the following hypotheses:

\begin{enumerate}[label=\textup{(H\arabic*)},leftmargin=3em]
\item\label{H1} \emph{Conformal completeness:} $\displaystyle\int_0^\infty\sqrt{\rho(r)}\dd r=\infty$, i.e.\ $s(r)\to\infty$ as $r\to\infty$.
\item\label{H2} \emph{Lower bound on the radial drift:} there exist $d>0$ and $s_1>0$ such that
\[
B(s)\ge\frac{d-1}{s}\qquad\text{for } s\ge s_1;
\]
equivalently, by Lemma~\ref{lem:reduction}(ii), $m(s)\,s^{1-d}$ is nondecreasing on $[s_1,\infty)$.
\item\label{H3} \emph{Non-explosion:}
\[
\int_0^\infty\frac{V_\rho(r)}{S(r)}\dd r=\int_0^\infty\frac{1}{S(r)}\int_0^r\rho(\tau)S(\tau)\dd\tau\dd r=\infty .
\]
\item\label{H4} \emph{Weighted volume integrability:} for every $c>0$ and $\delta>0$,
\[
\int_0^\infty S(r)\,e^{-c\,s(r)^{2+\delta}}\dd r<\infty .
\]
\end{enumerate}
Observe that the latter assumptions ensure that the conformal metric is complete, allow the construction of nontrivial solutions with controlled growth
and guarantee their membership in the weighted spaces considered here.
These hypotheses are used in the proofs below to recover the estimates in the original distance.

\begin{theorem}\label{thm:A}
Let $M=M^N_f$ and let $\rho$ be a smooth, positive, radial density satisfying \ref{H1}--\ref{H4}. Then for every $\delta>0$ there exist $C_\delta>0$ and a nontrivial classical solution $u$ of \eqref{eq:cauchy} such that
\begin{equation}\label{eq:growth}
|u(x,t)|\le C_\delta\exp\big\{C_\delta(1+s(r(x)))^{2+\delta}\big\}\qquad\text{in } M\times(0,T),
\end{equation}
and
\[
u\in L^2_{e^{-K(1+s(r))^{2+\delta}}}(M\times(0,T))\qquad\text{for every } K>2C_\delta .
\]
\end{theorem}

For polynomial models with $\rho=r^{-2}$, the radial drift is constant. Negative constant drifts do not satisfy \ref{H2}; the next proposition covers this case.

\begin{proposition}\label{prop:const}
Let $M=M_f^N$ and let $\rho$ be a smooth, positive, radial density. Assume \ref{H1}, \ref{H4} and
\[
B(s)=\beta_0\qquad(s\ge s_1)
\]
for some $s_1>0$ and $\beta_0\in\R$. For every $\delta>0$, there exist $C_\delta>0$ and a nontrivial classical solution $u$ of \eqref{eq:cauchy} satisfying
\[
|u(x,t)|\le C_\delta\exp\{C_\delta(1+s(r(x)))^{2+\delta}\}
\qquad\text{in }M\times(0,T).
\]
Moreover,
\[
u\in L^2_{e^{-K(1+s(r))^{2+\delta}}}(M\times(0,T))
\qquad\text{for every }K>2C_\delta.
\]
\end{proposition}

\begin{remark}\label{rem:hyp}
\begin{enumerate}[label=(\alph*)]
\item In \ref{H3} the lower limits may be replaced by any $r_1>0$ without affecting the divergence. Indeed, $V_\rho(r)/S(r)=O(r)$ near the pole. For each fixed $r_1>0$ there is a constant $C>0$ such that, for all sufficiently large $r$,
\[
\int_{r_1}^r\rho(\tau)S(\tau)\dd\tau
\le V_\rho(r)
\le C\int_{r_1}^r\rho(\tau)S(\tau)\dd\tau.
\]
Thus the two integrands are comparable at infinity.
\item By Remark~\ref{rem:conformal}, \ref{H1} is the completeness of $\rho g$ and \ref{H3} is the radial test for stochastic completeness of $(M,\rho g,\rho\mu)$.
\item \ref{H2} with $d=1$ means that $m=f^{N-1}\sqrt\rho$ is eventually nondecreasing. Values $d\ne1$ allow the Bessel-type drifts $(d-1)/s$ arising from polynomial models.
\item A convenient sufficient condition for \ref{H3} is $B(s)\le C(1+s)$ for large $s$ (Lemma~\ref{lem:feller-suff}).
\end{enumerate}
\end{remark}

\begin{remark}\label{rem:H3-fails}
Hypothesis \ref{H3} marks the boundary of the regime studied here. In the model setting considered above, \ref{H3} is precisely the radial stochastic-completeness test for the weighted diffusion associated with $(M,\rho g,\rho\mu)$. Hence its failure corresponds to stochastic incompleteness and, consequently, to nonuniqueness already in the bounded class. Sections~6--7 of \cite{GMR} provide related nonuniqueness criteria and examples for model manifolds. We do not consider this regime here.
\end{remark}

\subsection{The one-dimensional Tychonoff construction}\label{sec:1D}

We begin with two estimates used to construct solutions of $v_t=v_{ss}+B(s)v_s$.

\begin{lemma}\label{lem:gevrey}
Let $1<\sigma<2$ and $t_1<t_2$. There exist a nonnegative, nontrivial $g\in C^\infty(\R)$ with $\operatorname{supp}g\subset[t_1,t_2]$ and constants $C_g,L_g>0$ such that
\begin{equation}\label{eq:gevrey}
\sup_{t\in\R}|g^{(k)}(t)|\le C_gL_g^k(k!)^\sigma\qquad\text{for every } k\ge0 .
\end{equation}
\end{lemma}

\begin{proof}
Let $q=1/(\sigma-1)>1$ and $H(t)=\exp(-t^{-q})$ for $t>0$, $H(t)=0$ for $t\le0$. Fix $\theta=\sin(\pi/(4q))\in(0,1)$. For $t>0$, the closed disc $D_t=\{|z-t|\le\theta t\}$ lies in the sector $|\arg z|\le\pi/(4q)$. Hence, for the principal branch of $z^{-q}$ and $z\in D_t$,
\[
\operatorname{Re}(z^{-q})=|z|^{-q}\cos(q\arg z)\ge\frac{|z|^{-q}}{\sqrt2}\ge\frac{((1+\theta)t)^{-q}}{\sqrt2}=:c\,t^{-q}.
\]
The function $z\mapsto\exp(-z^{-q})$ is holomorphic on the right half-plane and bounded by $e^{-ct^{-q}}$ on $D_t$. Cauchy's estimate on $\partial D_t$ gives
\[
|H^{(k)}(t)|\le k!\,(\theta t)^{-k}e^{-ct^{-q}} .
\]
The maximum of $u\mapsto u^{k/q}e^{-cu}$ on $(0,\infty)$ is $(k/(cqe))^{k/q}$ and $k^k\le e^kk!$, so
\[
\sup_{t>0}t^{-k}e^{-ct^{-q}}\le(cq)^{-k/q}(k!)^{1/q}.
\]
Therefore $|H^{(k)}|\le A^k(k!)^{1+1/q}=A^k(k!)^\sigma$ on $\R$, with $A=\frac{1}{\theta(cq)^{1/q}}$.

Set $g(t)=H(t-t_1)H(t_2-t)$. By the Leibniz rule and $\binom kj^{1-\sigma}\le1$,
\[
|g^{(k)}|\le\sum_{j=0}^k\binom kj A^k(j!)^\sigma((k-j)!)^\sigma=A^k(k!)^\sigma\sum_{j=0}^k\binom kj^{1-\sigma}\le(k+1)A^k(k!)^\sigma\le(2A)^k(k!)^\sigma .
\]
Clearly $g\ge0$, $g\not\equiv0$ and $\operatorname{supp}g\subset[t_1,t_2]$.
\end{proof}

\begin{lemma}\label{lem:series}
Let $\vartheta>0$. There exist $C_1,C_2>0$ such that
\[
\sum_{k=0}^\infty\frac{z^k}{(k!)^\vartheta}\le C_1\exp\{C_2z^{1/\vartheta}\}\qquad\text{for every } z\ge0 .
\]
\end{lemma}

\begin{proof}
The claim is immediate for $z=0$. Assume $z>0$. Since $k!\ge(k/e)^k$, the $k$-th term is at most $(ze^\vartheta k^{-\vartheta})^k$. For $k\ge k_0:=\lceil(2ze^\vartheta)^{1/\vartheta}\rceil$ this is at most $2^{-k}$, so the tail is at most $2$. For $1\le k<k_0$, let $L=\log(ze^\vartheta)$; the maximum over real $k>0$ of $k(L-\vartheta\log k)$ equals $\vartheta e^{L/\vartheta-1}=\vartheta z^{1/\vartheta}$. Hence each of these terms is at most $e^{\vartheta z^{1/\vartheta}}$ and their number is at most $k_0\le1+(2e^\vartheta)^{1/\vartheta}z^{1/\vartheta}\le Ce^{z^{1/\vartheta}}$. Altogether the sum is at most $3+Ce^{(\vartheta+1)z^{1/\vartheta}}$.
\end{proof}

We now use the preceding Gevrey profile to construct Tychonoff-type solutions for drifts bounded from below by a Bessel drift.

\begin{proposition}\label{prop:tychonoff}
Let $s_1>0$, $d>0$ and $B\in C^\infty([s_1,\infty))$ with
\begin{equation}\label{eq:B-lower}
B(s)\ge\frac{d-1}{s}\qquad\text{for } s\ge s_1 ,
\end{equation}
and let $m(s)=\exp\int_{s_1}^sB$. Let $\delta>0$, $0<t_1<t_2<T$ and let $g$ be given by Lemma~\ref{lem:gevrey} with $\sigma=2-\vartheta$, $\vartheta=2/(2+\delta)$. Define $A_0\equiv1$ and
\begin{equation}\label{eq:Ak}
A_{k+1}(s)=\int_{s_1}^s\frac{1}{m(\xi)}\int_{s_1}^\xi m(\eta)A_k(\eta)\dd\eta\dd\xi,\qquad k\ge0 .
\end{equation}
Then
\begin{equation*}
v(s,t)=\sum_{k=0}^\infty g^{(k)}(t)A_k(s)
\end{equation*}
defines a function $v\in C^\infty((s_1,\infty)\times\R)\cap C^{2,1}([s_1,\infty)\times\R)$ such that:
\begin{enumerate}[label=\textup{(\roman*)}]
\item $v_t=v_{ss}+B(s)v_s$ in $[s_1,\infty)\times\R$;
\item $v(s,t)=0$ for $t\notin[t_1,t_2]$ and $v(s_1,t)=g(t)$ with $v_s(s_1,t)=0$;
\item there is $C_\delta>0$ such that $|v(s,t)|\le C_\delta\exp\{C_\delta s^{2+\delta}\}$ for $s\ge s_1$, $t\in\R$.
\end{enumerate}
\end{proposition}

\begin{proof}
\emph{Step 1: bounds on $A_k$.} From \eqref{eq:Ak}, $A_k\ge0$, $A_{k+1}(s_1)=A_{k+1}'(s_1)=0$ and $(mA_{k+1}')'=mA_k$. Since $m'=Bm$, this means
\begin{equation}\label{eq:Ak-ode}
A_{k+1}''+BA_{k+1}'=A_k .
\end{equation}
By \eqref{eq:B-lower}, for $s_1\le\eta\le\xi$,
\[
\frac{m(\eta)}{m(\xi)}=\exp\Big(-\int_\eta^\xi B\Big)\le\Big(\frac\eta\xi\Big)^{d-1}.
\]
Let $a_k=\frac{1}{4^k k!\,(d/2)_k}$, where $(\alpha)_k$ is the Pochhammer symbol, so that $a_{k+1}=a_k/((2k+2)(2k+d))$. We claim
\begin{equation}\label{eq:Ak-bound}
0\le A_k(s)\le a_ks^{2k},\qquad 0\le A_{k+1}'(s)\le\frac{a_k}{2k+d}\,s^{2k+1}.
\end{equation}
Indeed, if $A_k\le a_k\eta^{2k}$, then, since $d>0$,
\[
A_{k+1}'(\xi)\le a_k\,\xi^{1-d}\int_0^\xi\eta^{2k+d-1}\dd\eta=\frac{a_k}{2k+d}\,\xi^{2k+1},
\]
and integrating once more gives $A_{k+1}\le a_{k+1}s^{2k+2}$. Moreover $(d/2)_k/k!\ge\frac{d}{2k}\ge\frac d2\,2^{-k}$ for $k\ge1$ and $a_0=1$. Therefore
\begin{equation}\label{eq:ak}
a_k\le C_d\frac{2^{-k}}{(k!)^2}\qquad(k\ge0),
\qquad C_d=\max\{1,2/d\}.
\end{equation}
The numbers $a_ks^{2k}$ are the coefficients of the radial Tychonoff series for the Bessel operator $\partial_s^2+\frac{d-1}{s}\partial_s$; in this sense \eqref{eq:B-lower} reduces the problem to the Euclidean one.

\emph{Step 2: convergence.} By \eqref{eq:gevrey}, \eqref{eq:Ak-bound} and \eqref{eq:ak},
\[
|g^{(k)}(t)A_k(s)|\le C\frac{(As^2)^k}{(k!)^{2-\sigma}}=C\frac{(As^2)^k}{(k!)^\vartheta},
\]
and Lemma~\ref{lem:series} gives (iii), since $(s^2)^{1/\vartheta}=s^{2+\delta}$.
The same argument applies to the formally differentiated series. For $\partial_t$ we use $|g^{(k+1)}|\le C_gL_g(2^\sigma L_g)^k(k!)^\sigma$; for $\partial_s$ we use \eqref{eq:Ak-bound} and $a_{k-1}/(2k-2+d)=2k\,a_k$; for $\partial_s^2$ we use \eqref{eq:Ak-ode} and the local boundedness of $B$. Polynomial factors in $k$ are absorbed by a slightly larger geometric constant. Hence the series for $v,v_t,v_s,v_{ss}$ converge uniformly on $[s_1,\bar s]\times\R$ for every $\bar s>s_1$, so $v\in C^{2,1}([s_1,\infty)\times\R)$ and, by \eqref{eq:Ak-ode},
\[
v_{ss}+Bv_s=\sum_{k\ge1}g^{(k)}(A_k''+BA_k')=\sum_{k\ge1}g^{(k)}A_{k-1}=v_t .
\]

\emph{Step 3: regularity and support.} Since the equation is uniformly parabolic in one space dimension and $B$ is smooth, standard interior parabolic regularity yields $v\in C^\infty((s_1,\infty)\times\R)$. Since all derivatives of $g$ vanish outside $[t_1,t_2]$, so does $v$. Finally $A_k(s_1)=A_k'(s_1)=0$ for $k\ge1$ and $A_0\equiv1$, so $v(s_1,\cdot)=g$ and $v_s(s_1,\cdot)=0$.
\end{proof}

\subsection{Unboundedness and constant drift}

\begin{proposition}\label{prop:unbounded}
Under the assumptions of Proposition~\ref{prop:tychonoff}, suppose in addition that
\begin{equation}\label{eq:feller-s}
\int_{s_1}^\infty\frac{1}{m(\xi)}\int_{s_1}^\xi m(\eta)\dd\eta\dd\xi=\infty .
\end{equation}
Then $v$ is unbounded on $[\bar s,\infty)\times(0,T)$ for every $\bar s\ge s_1$.
\end{proposition}

\begin{proof}
Since $v$ is bounded on $[s_1,\bar s]\times(0,T)$, it suffices to show that $v$ is unbounded on $[s_1,\infty)\times(0,T)$. Suppose $|v|\le L$ there. For $\lambda>0$ let $V(s)=\int_0^Te^{-\lambda t}v(s,t)\dd t$, so that $|V|\le LT$. Since $v$ vanishes near $t=0$ and $t=T$, $\int_0^Te^{-\lambda t}v_t\dd t=\lambda V$. Differentiating under the integral sign and using Lemma~\ref{lem:reduction}(ii) we get
\[
(mV')'=\lambda mV,\qquad V(s_1)=G_\lambda:=\int_0^Te^{-\lambda t}g(t)\dd t>0,\qquad V'(s_1)=0 .
\]
Thus $V'(s)=\frac{\lambda}{m(s)}\int_{s_1}^smV$. As long as $V>0$ on $[s_1,s]$ we have $V'\ge0$, hence $V\ge G_\lambda$; by continuity $V\ge G_\lambda$ on $[s_1,\infty)$. Consequently
\[
V(s)\ge G_\lambda\Big(1+\lambda\int_{s_1}^s\frac{1}{m(\xi)}\int_{s_1}^\xi m(\eta)\dd\eta\dd\xi\Big)\longrightarrow\infty ,
\]
contradicting $|V|\le LT$.
\end{proof}

\begin{lemma}\label{lem:feller-suff}
Let $B\in C^\infty([s_1,\infty))$ satisfy $B(s)\le C(1+s)$ for $s\ge s_1$. Then \eqref{eq:feller-s} holds.
\end{lemma}

\begin{proof}
For $s\ge s_1+1$ let $\ell_s=(1+s)^{-1}\le1$. For $\eta\in[s-\ell_s,s]$,
\[
\frac{m(\eta)}{m(s)}=\exp\Big(-\int_\eta^sB\Big)\ge e^{-C(1+s)\ell_s}=e^{-C}.
\]
Hence $\frac1{m(s)}\int_{s_1}^sm\ge e^{-C}\ell_s$ and $\int^\infty\ell_s\dd s=\infty$.
\end{proof}

\begin{remark}
Condition \eqref{eq:feller-s} is Feller's non-explosion test for the diffusion generated by $\partial_s^2+B\partial_s$ \cite{Fel52}. If $B(s)\ge cs^\kappa$ for large $s$, with $c>0$ and $\kappa>1$, then
\[
\frac1{m(s)}\int_{s_1}^s m(\eta)\dd\eta\le Cs^{-\kappa}
\qquad\text{for large }s.
\]
Indeed, for sufficiently large $\eta\le s$,
\[
\frac{m(\eta)}{m(s)}
\le\exp\left\{-c\int_\eta^s\tau^\kappa\dd\tau\right\}.
\]
Splitting the integral at $s/2$ gives the stated bound. Since $\kappa>1$, the integral in \eqref{eq:feller-s} is finite.
\end{remark}

The constant-drift case, which will be needed at the critical power $a=2$, follows by a simple translation of a solution of the one-dimensional heat equation.

\begin{proposition}\label{prop:shift}
Let $\beta_0\in\R$, $\delta>0$ and $0<t_1<t_2<T$. There exist $\bar s_1>0$ and $v\in C^\infty([\bar s_1,\infty)\times[0,T])$ such that:
\begin{enumerate}[label=\textup{(\roman*)}]
\item $v_t=v_{ss}+\beta_0v_s$;
\item $v(s,t)=0$ for $t\notin[t_1,t_2]$;
\item $|v(s,t)|\le C_\delta\exp\{C_\delta s^{2+\delta}\}$ for $s\ge\bar s_1$;
\item $v$ is unbounded on $[\bar s,\infty)\times(0,T)$ for every $\bar s\ge\bar s_1$.
\end{enumerate}
\end{proposition}

\begin{proof}
Apply Propositions~\ref{prop:tychonoff} and~\ref{prop:unbounded} with $s_1=1$, $B\equiv0$ and $d=1$; then $m\equiv1$ and \eqref{eq:feller-s} holds trivially. We obtain $W\in C^\infty((1,\infty)\times\R)$ with $W_t=W_{yy}$, $W=0$ for $t\notin[t_1,t_2]$, $|W(y,t)|\le Ce^{Cy^{2+\delta}}$ and $W$ unbounded on $[\bar y,\infty)\times(0,T)$ for every $\bar y\ge1$. Let $\bar s_1=2+|\beta_0|T$ and
\[
v(s,t)=W(s+\beta_0t,\,t),\qquad s\ge\bar s_1,\ t\in[0,T].
\]
Then $s+\beta_0t\ge2$, so $v$ is smooth and $v_t=\beta_0W_y+W_t$, $v_s=W_y$, $v_{ss}=W_{yy}$, so that $v_{ss}+\beta_0v_s-v_t=W_{yy}-W_t=0$. Properties (ii) and (iii) follow from those of $W$, since $s+\beta_0t\le s+|\beta_0|T\le2s$. If $(y_n,t_n)$ satisfy $y_n\to\infty$ and $|W(y_n,t_n)|\to\infty$, then $s_n=y_n-\beta_0t_n\to\infty$ and $|v(s_n,t_n)|\to\infty$, which gives (iv).
\end{proof}

\subsection{Global correction and completion of the proofs}

We first prove the correction lemma needed to extend the exterior construction to the whole manifold.

\begin{lemma}\label{lem:correction}
Let $(M,g)$ be a Riemannian manifold, $\rho\in C^\infty(M)$ positive and $F\in C^\infty(M\times[0,T])$ with compact support in $x$ and $F(\cdot,t)=0$ for $t$ in a neighborhood of $0$. Then there exists a classical solution $w$ of
\[
\begin{cases}\rho\,\partial_tw-\Delta w=F & \text{in } M\times(0,T],\\ w=0 & \text{on } M\times\{0\},\end{cases}
\]
such that $|w(x,t)|\le At$, where
\[
A:=\sup_{\operatorname{supp}_x F\times[0,T]}\frac{|F(x,t)|}{\rho(x)}<\infty.
\]
\end{lemma}

\begin{proof}
Let $\Omega_j$ be a smooth exhaustion of $M$ by relatively compact domains containing the spatial support of $F$. On each $\Omega_j$, solve $\rho\,\partial_tw_j-\Delta w_j=F$ in $\Omega_j\times(0,T]$, with $w_j=0$ on $\partial\Omega_j\times(0,T]$ and on $\Omega_j\times\{0\}$; the data are compatible since $F$ vanishes near $t=0$. Since $\rho A\ge|F|$, the functions $\pm At$ are a supersolution and a subsolution, so $|w_j|\le At$ by the maximum principle. Interior Schauder estimates and a diagonal argument yield a locally smooth limit $w$ solving the equation and the bound $|w|\le At$ passes to the limit.
\end{proof}

\begin{proof}[Proof of Theorem~\ref{thm:A}]
Let $d>0$ and $s_1>0$ be given by \ref{H2} and let $r_1=r(s_1)$, which is well defined by \ref{H1}. Fix $\delta>0$ and $0<t_1<t_2<T$ and let $v$ be given by Proposition~\ref{prop:tychonoff}. By \ref{H3}, Remark~\ref{rem:hyp}(a) and Lemma~\ref{lem:reduction}(iii), condition \eqref{eq:feller-s} holds, so by Proposition~\ref{prop:unbounded} $v$ is unbounded on $[\bar s,\infty)\times(0,T)$ for every $\bar s\ge s_1$.

Let $U(x,t)=v(s(r(x)),t)$ for $r(x)\ge r_1$. By Lemma~\ref{lem:reduction}(i), $\rho\,U_t=\Delta U$ for $r>r_1$. Choose $r_1<R_1<R_2$ and a smooth radial cutoff $\chi$ with $\chi=0$ for $r\le R_1$ and $\chi=1$ for $r\ge R_2$. Extend $\chi U$ by zero to $M$ and set
\[
F=\rho\,\partial_t(\chi U)-\Delta(\chi U)=-\big(2\chi'U_r+\chi''U+(N-1)h\chi'U\big).
\]
Then $F$ is smooth, supported in $\{R_1\le r\le R_2\}\times[t_1,t_2]$ and vanishes near $t=0$. Let $w$ be given by Lemma~\ref{lem:correction} with datum $-F$ and set
\[
u=\chi U+w .
\]
Then $\rho\,u_t-\Delta u=F-F=0$ and $u\to0$ locally uniformly as $t\downarrow0$, since $\chi U=0$ for $t<t_1$ and $|w|\le At$. Hence $u$ is a classical solution of \eqref{eq:cauchy}.

The solution is nontrivial: $w$ is bounded, whereas $\chi U=U$ is unbounded on $\{r\ge R_2\}\times(0,T)$. By Proposition~\ref{prop:tychonoff}(iii),
\[
|u|\le|U|+AT\le C_\delta\exp\{C_\delta(1+s(r))^{2+\delta}\}
\]
after enlarging $C_\delta$, which is \eqref{eq:growth}. Finally, for $K>2C_\delta$, by \ref{H4},
\[
\int_0^T\!\!\int_M|u|^2e^{-K(1+s(r))^{2+\delta}}\dd\mu\dd t\le C\,T\,\omega_{N-1}\int_0^\infty S(r)e^{-(K-2C_\delta)s(r)^{2+\delta}}\dd r<\infty . \qedhere
\]
\end{proof}

\begin{proof}[Proof of Proposition~\ref{prop:const}]
The proof is the same, with Proposition~\ref{prop:shift} (applied with $\beta_0$) in place of Propositions~\ref{prop:tychonoff} and~\ref{prop:unbounded}, on $[\max\{s_1,\bar s_1\},\infty)$.
\end{proof}

\subsection{Proofs of the criteria in the original distance}

\begin{proof}[Proof of Theorem~\ref{thm:sharp}]
Since $\rho$ is continuous, positive and equal to $r^{-a}$ for $r\ge R_0$, there are $c_1,c_2>0$ such that
\[
c_1(1+r)^{-a}\le\rho(r)\le c_2(1+r)^{-a}\qquad\text{for all } r\ge0.
\]
In particular, the completeness condition \eqref{eq:GMR-complete} holds. Set $b=1-a/2>0$. Since $\rho(r)=r^{-a}$ for $r\ge R_0$,
\begin{equation}\label{eq:s-exact-subcritical}
s(r)=\frac{r^b}{b}+\kappa
\qquad\text{for } r\ge R_0,
\end{equation}
for a suitable constant $\kappa$. Hence \ref{H1} holds and $s(r)\asymp r^b$. Moreover,
\begin{equation}\label{eq:B-r-subcritical}
B(s(r))=r^{-b}\left(r\frac{S'(r)}{S(r)}-\frac a2\right).
\end{equation}
Condition \eqref{eq:sharp-drift-r} says that
\[
\liminf_{r\to\infty}\left(r\frac{S'(r)}{S(r)}-\frac a2\right)>-b.
\]
Combining this with \eqref{eq:s-exact-subcritical} and \eqref{eq:B-r-subcritical}, we obtain
\[
\liminf_{s\to\infty}sB(s)>-1.
\]
Therefore there exist $d>0$ and $s_1>0$ such that
\[
B(s)\ge\frac{d-1}{s}\qquad\text{for } s\ge s_1,
\]
which is \ref{H2}. By Lemma~\ref{lem:reduction}(iii) and Remark~\ref{rem:hyp}(a), condition \eqref{eq:sharp-feller-r} is exactly \ref{H3}. Finally, given $c>0$ and $\delta>0$, from $s(r)\asymp r^b$ we have
\[
e^{-c s(r)^{2+\delta}}\le e^{-c' r^{2-a+b\delta}}
\]
for all large $r$ and some $c'>0$. Thus \eqref{eq:sharp-volume-r}, with $\varepsilon=b\delta$, gives \ref{H4}. Theorem~\ref{thm:A} is therefore applicable.

The weight $\psi(r)=C(1+r)^{2-a}$ satisfies \eqref{eq:GMR-a-thm}, so Theorem~\ref{thm:GMR-a} yields uniqueness. Given $\varepsilon>0$, choose $\delta=\varepsilon/b$ and let $u$ be the nontrivial solution given by Theorem~\ref{thm:A}. Since $(1+s)^{2+\delta}\le C'(1+r)^{2-a+\varepsilon}$ for large $r$, the growth estimate \eqref{eq:growth-original-subcritical} follows after enlarging the constant. The weighted membership in (b) follows exactly as in Theorem~\ref{thm:A}. Moreover,
\[
\int^\infty \frac{r^{1-a}}{(1+r)^{2-a+\varepsilon}}\dd r<\infty,
\]
so this class lies outside the range of Theorem~\ref{thm:GMR-a}.

\end{proof}

\begin{proof}[Proof of Theorem~\ref{thm:sharp-critical}]
Since $\rho$ is continuous, positive and equal to $r^{-2}$ for $r\ge R_0$, there are $c_1,c_2>0$ such that
\[
c_1(1+r)^{-2}\le\rho(r)\le c_2(1+r)^{-2}\qquad\text{for all } r\ge0.
\]
The completeness condition \eqref{eq:GMR-complete} holds also in this case. For $r\ge R_0$,
\begin{equation}\label{eq:s-exact-critical}
s(r)=\log r+\kappa,
\qquad
B(s(r))=r\frac{S'(r)}{S(r)}-1.
\end{equation}
Thus \ref{H1} holds. If \eqref{eq:sharp-drift-r-critical} is satisfied, then, since $s(r)/\log r\to1$,
\[
\liminf_{s\to\infty}sB(s)>-1,
\]
and hence \ref{H2} holds for some $d>0$. Conditions \eqref{eq:sharp-feller-r-critical} and \eqref{eq:sharp-volume-r-critical} give \ref{H3} and \ref{H4}, respectively, the latter because $s(r)\asymp\log r$. Hence Theorem~\ref{thm:A} applies. If instead \eqref{eq:sharp-power-critical} holds, then by \eqref{eq:s-exact-critical}
\[
B(s)=\beta_0-1
\]
for all sufficiently large $s$ and Proposition~\ref{prop:const} applies; its hypotheses \ref{H1} and \ref{H4} follow from \eqref{eq:s-exact-critical} and \eqref{eq:sharp-volume-r-critical}.

The weight $\psi(r)=C(\log(e+r))^2$ satisfies \eqref{eq:GMR-2-thm}, so Theorem~\ref{thm:GMR-2} gives uniqueness. Given $\varepsilon>0$, take $\delta=\varepsilon$ in Theorem~\ref{thm:A} or Proposition~\ref{prop:const}. By \eqref{eq:s-exact-critical}, $(1+s)^{2+\delta}\le C'(\log(e+r))^{2+\varepsilon}$ for large $r$ and therefore the growth estimate \eqref{eq:growth-original-critical} and the stated weighted membership follow. Finally,
\[
\int^\infty\frac{\log r}{r(\log r)^{2+\varepsilon}}\dd r<\infty,
\]
which shows that the constructed class lies outside the range of Theorem~\ref{thm:GMR-2}.
\end{proof}

\section{Proofs of the applications}\label{sec:proofs}

We prove the statements of Section~\ref{sec:results}. For power densities on models, we apply Theorems~\ref{thm:sharp} and~\ref{thm:sharp-critical}. For logarithmically corrected densities and model ends, we use the auxiliary constructions of Section~\ref{sec:general-proofs}.

\begin{proof}[Proof of Theorem~\ref{thm:poly}]
For $r\ge R_0$ we have $S(r)=cr^\beta$, hence
\[
r\frac{S'(r)}{S(r)}=\beta,
\]
and $M$ has infinite volume since $\beta>0$.

Since $\beta>a-1$, condition \eqref{eq:sharp-drift-r} is immediate. Moreover,
\[
\frac{1}{S(r)}\int_{R_0}^r\tau^{-a}S(\tau)\dd\tau
\asymp r^{1-a},
\]
so \eqref{eq:sharp-feller-r} holds because $a<2$. Finally, for every $c>0$ and $\varepsilon>0$,
\[
\int_{R_0}^\infty r^\beta e^{-c r^{2-a+\varepsilon}}\dd r<\infty,
\]
which is \eqref{eq:sharp-volume-r}. Hence Theorem~\ref{thm:sharp} applies.
\end{proof}

\begin{proof}[Proof of Theorem~\ref{thm:poly-critical}]
Since $S(r)=cr^\beta$ for large $r$ and $\beta>0$, the manifold has infinite volume.
Condition \eqref{eq:sharp-power-critical} holds by assumption. Furthermore,
\[
\int_{R_0}^\infty r^\beta e^{-c(\log r)^{2+\varepsilon}}\dd r
=\int_{\log R_0}^\infty e^{(\beta+1)y-cy^{2+\varepsilon}}\dd y<\infty,
\]
so \eqref{eq:sharp-volume-r-critical} holds. To verify \eqref{eq:sharp-feller-r-critical}, if $\beta>1$ the integrand is asymptotic to a positive multiple of $r^{-1}$, if $\beta=1$ it is asymptotic to $(\log r)/r$ and if $0<\beta<1$ it is bounded below by a positive multiple of $r^{-\beta}$ for large $r$. In all cases the integral diverges. Hence Theorem~\ref{thm:sharp-critical} applies.
\end{proof}

\begin{proof}[Proof of Corollary~\ref{cor:euclid}]
Apply Theorem~\ref{thm:poly} with $\beta=N-1$. Since $N\ge2$ and $a<2$, we have $\beta>a-1$.
\end{proof}

\begin{proof}[Proof of Corollary~\ref{cor:euclid-critical}]
Apply Theorem~\ref{thm:poly-critical} with $\beta=N-1>0$.
\end{proof}

\begin{proof}[Proof of Theorem~\ref{thm:exponential}]
Since $c,q>0$, the manifold has infinite volume. Let
\[
I(r)=\int_{R_0}^r\tau^{\beta-a}e^{c\tau^q}\dd\tau.
\]
Both $I(r)$ and $r^{\beta-a-q+1}e^{cr^q}/(cq)$ tend to infinity. Their derivatives have ratio tending to one, so l'H\^opital's rule gives
\begin{equation*}
\frac{I(r)}{S(r)}\sim\frac{1}{cq}r^{1-a-q}.
\end{equation*}
Thus \eqref{eq:sharp-feller-r} holds because $a+q\le2$, including equality. Moreover,
\[
r\frac{S'(r)}{S(r)}+1-a
=\beta+1-a+cqr^q\longrightarrow\infty,
\]
which proves \eqref{eq:sharp-drift-r}. Finally, for any $c_*>0$ and $\varepsilon>0$, since $q\le2-a<2-a+\varepsilon$,
\[
r^\beta e^{cr^q-c_*r^{2-a+\varepsilon}}
\le r^\beta e^{-\frac{c_*}{2}r^{2-a+\varepsilon}}
\]
for all sufficiently large $r$. The right-hand side is integrable, so \eqref{eq:sharp-volume-r} holds. Theorem~\ref{thm:sharp} now gives both conclusions.
\end{proof}

\begin{proof}[Proof of Theorem~\ref{thm:hyp}]
Here $S(r)=\sinh^{N-1}r$, so
\[
r\frac{S'(r)}{S(r)}+1-a=(N-1)r\coth r+1-a>0
\]
for large $r$ and \eqref{eq:sharp-drift-r} holds. Since $V_\rho(r)\to\infty$, we compare $V_\rho(r)$ with $\rho(r)S(r)$. By de l'H\^opital's rule,
\[
\frac{V_\rho(r)}{\rho(r)S(r)}\longrightarrow\frac{1}{N-1},
\]
because
\[
\frac{(\rho S)'(r)}{\rho(r)S(r)}=(N-1)\coth r-\frac ar\longrightarrow N-1.
\]
Therefore
\[
\frac{V_\rho(r)}{S(r)}\sim\frac{r^{-a}}{N-1}.
\]
Consequently \eqref{eq:sharp-feller-r} holds exactly when $a\le1$. Finally $S(r)\le e^{(N-1)r}$, while $2-a+\varepsilon>1$ for every $\varepsilon>0$ because $a\le1$; hence \eqref{eq:sharp-volume-r} holds. Since $\Hy^N$ has infinite volume, Theorem~\ref{thm:sharp} applies.
\end{proof}

\begin{proof}[Proof of Theorem~\ref{thm:curv}]
By \eqref{eq:riccati}, $\Sec_{\rm rad}\le0$ means $f''\ge0$, so $f'\ge f'(0)=1$ and $f(r)\ge r$. Hence $M$ has infinite volume and $h>0$. Since $S'/S=(N-1)h$,
\[
r\frac{S'(r)}{S(r)}+1\ge1,
\]
so \eqref{eq:sharp-drift-r} holds with $a=0$.
We claim that $h(r)\le A(1+r)$ for $r\ge1$, where $A^2\ge C_0$ and $2A>h(1)$. Otherwise there is a first $r_*>1$ with $h(r_*)=A(1+r_*)$ and then $h'(r_*)\ge A$. But by \eqref{eq:riccati},
\[
h'(r_*)=-\Sec_{\rm rad}(r_*)-h(r_*)^2\le(C_0-A^2)(1+r_*)^2\le0<A,
\]
a contradiction. Hence $0<(N-1)h(r)\le C(1+r)$ for large $r$. By Lemma~\ref{lem:feller-suff}, applied with $s=r$ and $m=S$, together with Lemma~\ref{lem:reduction}(iii), condition \eqref{eq:sharp-feller-r} follows. Moreover
\[
\log S(r)=\log S(1)+(N-1)\int_1^r h(\tau)\dd\tau\le C(1+r)^2.
\]
Thus, for every $c>0$ and $\varepsilon>0$,
\[
\int_1^\infty S(r)e^{-c r^{2+\varepsilon}}\dd r<\infty,
\]
which is \eqref{eq:sharp-volume-r}. Therefore Theorem~\ref{thm:sharp}, with $a=0$, applies.
\end{proof}

\begin{proof}[Proof of Theorem~\ref{thm:log}]
We first verify the hypotheses of the general construction in Section~\ref{sec:conformal-results}.
For $r\ge R_0$ we have $(N-1)h=\beta/r$ and $\rho'/(2\rho)=-1/r-\gamma/(2r\log r)$, hence
\[
s(r)=s(R_0)+\frac{(\log r)^{1-\gamma/2}-(\log R_0)^{1-\gamma/2}}{1-\gamma/2},\qquad B=(\log r)^{\gamma/2}\Big(\beta-1-\frac{\gamma}{2\log r}\Big).
\]
Thus \ref{H1} holds, $s\asymp(\log r)^{1-\gamma/2}$ and $B>0$ for large $r$, which gives \ref{H2} with $d=1$. Since $\beta>1$, $V_\rho(r)\to\infty$. Comparing $V_\rho(r)$ with $r\rho(r)S(r)$ and applying de l'H\^opital's rule, we obtain
\[
\frac{V_\rho(r)}{r\rho(r)S(r)}
\longrightarrow \frac{1}{\beta-1},
\]
because
\[
\frac{\dd}{\dd r}\bigl(r\rho(r)S(r)\bigr)
=(\beta-1+o(1))\rho(r)S(r).
\]
Consequently,
\[
\frac{V_\rho(r)}{S(r)}\sim\frac{r\rho(r)}{\beta-1}
=\frac{1}{(\beta-1)r(\log r)^{\gamma}},
\]
so \ref{H3} holds because $\gamma\le1$. For \ref{H4}, set $y=\log r$ and $p=(1-\gamma/2)(2+\delta)$; since $\gamma\le1$, $p>1$ and $\int^\infty e^{(\beta+1)y-cy^p}\dd y<\infty$.

(a) We apply the general uniqueness criterion established in \cite[Theorem~2.4]{GMR}, with $\rho_1=\rho_2=\rho$. The manifold has infinite volume and \eqref{eq:GMR-complete} holds because, along a ray parametrized by arclength, $\sqrt\rho\ge c(C+\tau)^{-1}(\log(C+\tau))^{-1/2}$, which is not integrable. Let $\psi(r)=C(\log(e+r))^{2-\gamma}$. For large $r$,
\begin{gather*}
\int_0^r\sqrt{\rho}\asymp(\log r)^{1-\gamma/2},\qquad\sqrt{\rho(r)}=\frac{1}{r(\log r)^{\gamma/2}},\\
\psi(r)+\log\rho(r)=C(\log r)^{2-\gamma}-2\log r+O(\log\log r).
\end{gather*}
If $\gamma<1$, the last quantity is comparable to $(\log r)^{2-\gamma}$; if $\gamma=1$ and $C>2$, it is comparable to $\log r$. Consequently, the integral condition required in \cite[Theorem~2.4]{GMR} is satisfied, since its integrand is comparable to $1/(r\log r)$. Moreover
\[
\psi'+\frac{\rho'}{\rho}=\frac{1}{r}\Big(C(2-\gamma)(\log r)^{1-\gamma}(1+o(1))-2-\frac{\gamma}{\log r}\Big)\ge0
\]
for large $r$, under the same restrictions on $C$. Therefore \cite[Theorem~2.4]{GMR} gives uniqueness.

(b) Theorem~\ref{thm:A} gives, for every $\delta>0$, a nontrivial solution satisfying \eqref{eq:growth}. Since $s\le C(\log(e+r))^{1-\gamma/2}$ and $(1-\gamma/2)(2+\delta)=2-\gamma+\varepsilon$ with $\varepsilon=(1-\gamma/2)\delta$, the membership follows as in the proof of Theorem~\ref{thm:sharp}.
\end{proof}

\begin{proof}[Proof of Theorem~\ref{thm:ends}]
On each end, the global distance and the radial coordinate differ by a bounded amount:
\begin{equation}\label{eq:ends-distance}
|R(x)-r_j(x)|\le C_j\qquad\text{for all sufficiently large }r_j(x).
\end{equation}
Indeed, fix a radial cross-section inside $E_j$. Any path from $o$ to a point beyond that cross-section must cross it and its remaining length is at least the change in $r_j$. Conversely, a path to the cross-section followed by a radial segment gives the upper bound; the cross-section is compact.
Since there are finitely many ends and $\rho$ is positive on the compact core, \eqref{eq:ends-distance} implies
\[
c_1(1+R(x))^{-a}\le\rho(x)\le c_2(1+R(x))^{-a}
\qquad(x\in M)
\]
for some $c_1,c_2>0$. The uniqueness assertion follows from \cite[Theorem~2.2]{GMR}, which holds on complete manifolds without a pole assumption, with $\psi(R)=C(1+R)^{2-a}$.

For nonuniqueness, fix the end $E_1$ and write $r=r_1$, $S=S_1$ there. Set $b=1-a/2>0$ and use the coordinate
\[
s=\frac{r^b}{b},\qquad m(s)=S(r(s))r(s)^{-a/2}.
\]
The radial equation on this end becomes $v_t=v_{ss}+B(s)v_s$, with
\[
B(s(r))=r^{-b}\left(r\frac{S'(r)}{S(r)}-\frac a2\right),\qquad
sB(s)=\frac{rS'(r)/S(r)-a/2}{b}.
\]
By \eqref{eq:ends-drift}, $\liminf_{s\to\infty}sB(s)>-1$, so \eqref{eq:B-lower} holds on a sufficiently distant part of the end for some $d>0$. Condition \eqref{eq:ends-feller} gives \eqref{eq:feller-s} after changing variables. The lower limits can be increased without affecting divergence: the full and truncated inner integrals are comparable for large $r$, since their difference is a fixed constant and the truncated integral is eventually bounded below by a positive constant.
Given $\varepsilon>0$, take $\delta=\varepsilon/b$ in Propositions~\ref{prop:tychonoff} and~\ref{prop:unbounded}. They yield an exterior solution $U(x,t)=v(s(r(x)),t)$ on $E_1$ which vanishes near $t=0$, is unbounded on every tail of the end and satisfies
\[
|U(x,t)|\le C_\varepsilon
\exp\{C_\varepsilon(1+r(x))^{2-a+\varepsilon}\}.
\]
Choose a smooth cutoff $\chi$ on $E_1$ that vanishes before a sufficiently large cross-section and equals one beyond a larger one. Extend $\chi U$ by zero to $M$. The error
\[
F=\rho\,\partial_t(\chi U)-\Delta(\chi U)
=-2\langle\nabla\chi,\nabla U\rangle-U\Delta\chi
\]
has compact spatial support and vanishes near $t=0$. By Lemma~\ref{lem:correction}, there is a solution $w$ with forcing $-F$, zero initial datum and $|w|\le At$. Thus $u=\chi U+w$ solves \eqref{eq:cauchy} on $M$. It is nontrivial because $w$ is bounded and $U$ is unbounded on every tail of $E_1$.
By \eqref{eq:ends-distance}, for a suitable $D_\varepsilon>0$,
\[
|u(x,t)|\le D_\varepsilon
\exp\{D_\varepsilon(1+R(x))^{2-a+\varepsilon}\}.
\]
Finally, \eqref{eq:ends-distance} and \eqref{eq:ends-volume}, together with the finiteness of the number of ends, imply
\[
\int_M e^{-c(1+R(x))^{2-a+\varepsilon}}\dd\mu(x)<\infty
\qquad(c>0).
\]
Choosing $K_\varepsilon>2D_\varepsilon$ proves the required weighted integrability.
\end{proof}

\noindent{\bf Acknowledgement} 

\noindent The second and the third authors are members of ``Gruppo Nazionale per Analisi Matematica e le Applicazioni'' (GNAMPA) of the ``Istituto Nazionale di Alta Matematica'' (INdAM, Italy).
\
\

\noindent{\bf Data availability statement}

\noindent Data sharing not applicable to this article as no datasets were generated or analyzed during the current study.

\

\end{document}